\documentclass[sn-mathphys-num]{sn-jnl}% Math and Physical Sciences Numbered Reference Style
\usepackage{calc}
\usepackage{graphicx}%
\usepackage{multirow}%
\usepackage{amsmath,amssymb,amsfonts}%
\usepackage{amsthm}%
\usepackage{mathrsfs}%
\usepackage[title]{appendix}%
\usepackage{xcolor}%
\usepackage{textcomp}%
\usepackage{manyfoot}%
\usepackage{booktabs}%
\usepackage{algorithm}%
\usepackage{algorithmicx}%
\usepackage{algpseudocode}%
\usepackage{listings}%
  \usepackage{graphicx}
\usepackage{enumitem}
  \usepackage{epstopdf}
  \usepackage{pifont}
\theoremstyle{thmstyleone}%
\newtheorem{theorem}{Theorem}%  meant for continuous numbers
\newtheorem{proposition}{Proposition}%
\newtheorem{lemma}{Lemma}
\theoremstyle{thmstyletwo}%
\theoremstyle{definition}
\newtheorem{example}{Example}%
\newtheorem{remark}{Remark}%

\theoremstyle{thmstylethree}%
\newtheorem{definition}{Definition}%

\begin{document}

\title[Article Title]{Walsh and Rademacher function systems in fractal measure spaces $L^2(\mu)$}

%%=============================================================%%
%% GivenName	-> \fnm{Joergen W.}
%% Particle	-> \spfx{van der} -> surname prefix
%% FamilyName	-> \sur{Ploeg}
%% Suffix	-> \sfx{IV}
%% \author*[1,2]{\fnm{Joergen W.} \spfx{van der} \sur{Ploeg}
%%  \sfx{IV}}\email{iauthor@gmail.com}
%%=============================================================%%

\author[*a]{\fnm{Shan-Feng} \sur{Yi}}

\affil[a]{\orgdiv{School of Mathematics Sciences}, \orgname{Guizhou Normal University}, \orgaddress{Guiyang, \postcode{550001}, P. R. China}}

\author[b]{\fnm{Meng-Ke} \sur{Zhang}}

\affil[b]{\orgdiv{ School of Mathematics and Statistics}, \orgname{ Central China Normal University}, \orgaddress{Hubei, \postcode{430079},  P. R. China}}

%\author*[2]{\fnm{11} \sur{11}}\email{11}

%\affil*[2]{\orgdiv{22}, \orgname{22}, \orgaddress{22, \postcode{22}, 22}}

%%==================================%%
%% Sample for unstructured abstract %%
%%==================================%%

\abstract{\unboldmath In this paper, we study the existence of Walsh orthogonal bases in the famous fractal measure spaces ${L^2(\mu_{4,\{0,2\}})}$ and ${L^2(\mu_{3,\{0,2\}})}$. We first prove an interesting result that there is a Walsh orthogonal basis in  ${L^2(\mu_{4,\{0,2\}})}$, which has the same spectrum $\Lambda_0$ as the classical exponential orthogonal basis, where 
	$$\Lambda_0:=\left\{\sum_{k=0}^{n}a_k 4^k: a_k\in\{0,1\},~n\in\mathbb{N}\right\}.$$
	
And we fully characterize the eigenvalue problem of the Walsh spectral pair $(\mu_{4,\{0,2\}},\Lambda_0)$. Our example shows that Walsh orthogonal basis has better convergence than exponential orthogonal basis in solving some problems. Further, we prove that there are at least four mutually orthogonal Walsh functions in ${L^2(\mu_{3,\{0,2\}})}$, which differs from the fact that there are at most two mutually orthogonal exponential functions in this space. Finally, we demonstrate  that there is no non-atomic Borel probability measure measure $\mu$ such that the Rademacher function system, a renowned subset of the Walsh function system, forms an orthogonal basis in ${L^2(\mu)}$. This reveals an important anti-spectral result: not every countable subset of the set of natural numbers can serve as the Walsh spectrum of a certain fractal measure.}

\keywords{
		Spectral measure $\cdot$ Fractal $\cdot$ Orthogonal basis $\cdot$ Walsh function system $\cdot$  Rademacher function system}

%%\pacs[JEL Classification]{D8, H51}

\pacs[MSC Classification]{42C05 $\cdot$ 28A80 $\cdot$ 28A25 $\cdot$ 42C30}

	\footnotetext[1]{*Corresponding author.}
	\footnotetext[2]{Emails: ysfmath@163.com (S-F Yi), zmk@mails.ccnu.edu.cn (M-K Zhang).}

\maketitle
\tableofcontents
\section{Introduction}

\subsection{Historical background and actuality}

The theory of spectral  measure lies at the intersection of fractal geometry and harmonic (Fourier) analysis. Its core problem is whether the Hilbert space $L^2(\mu)$ associated with a singular fractal measure $\mu$ admits a complex exponential orthonormal basis

\begin{equation}\label{e1}
	\left\{e^{2\pi i\langle\lambda, x\rangle}:\lambda\in\Lambda\right\}.
\end{equation}

 \bigskip

\noindent If such a basis exists, $\mu$, $\Lambda$ and $(\mu,\Lambda)$ are called a \textit{\textbf{spectral measure}}, a \textit{\textbf{spectrum}} and a  \textit{\textbf{spectral pair}}, respectively.  At present, spectral measure theory has been widely applied in modern science and engineering, for instance, it provides core theoretical support for digital signal processing, data compression,  wireless communication coding, and also lays a solid mathematical foundation for the measurement theory of quantum mechanics (see e.g.,  \cite{vonneumann1955mathematical,oppenheim2009discrete,rudi1962fourier,lax2002functional,Mallat2009,reed1980methods}).

 Historically, in 1974, Fuglede \cite{fuglede1974commuting} studied the Lebesgue measure supported on a  measurable set $\Omega\subseteq \mathbb{R}^d$ and proposed his celebrated conjecture: $\Omega$ is a spectral set if and only if $\Omega$ tiles the space $\mathbb{R}^d$ by translations. Until now, this conjecture has been disproved in three dimensions and higher dimensions, while the cases in one and two dimensions remain open problems \cite{tao2004fuglede,kolountzakismatolcsi2006fuglede,farkasmatolcsimora2006fuglede}. In the early stages of research on this conjecture, only absolutely continuous Lebesgue measure was considered, singular fractal measures were not yet involved. In 1981, Hutchinson \cite{hutchinson1981fractals} established the theory of iterated function systems and self similarity measures, which provided powerful tools for studying fractal measures. The field of fractal spectral measures  took a decisive turn in 1998, when Jorgensen and Pedersen \cite{jorgensen1998dense} discovered the first singular continuous spectral measure based on Hutchinson’s theory, i.e., the $1/4$‑Cantor measure \(\mu_{4,\{0,2\}}\), which is generated by the iterated function system (IFS):  $$\varphi _0(x)=\frac{x}{4}~~\text{and}~~\varphi _2(x)=\frac{x+2}{4},$$ 
 and supported on the $1/4$-Cantor set $C_{4}$, where $C_{4}$ can be expressed in quaternary as
 \begin{equation}\label{E222}
 	C_4 = \left\{ \sum_{k=1}^{n} 4^{-k} b_k : b_k \in \{0,2\},\, n \in \mathbb{N} \right\}
 \end{equation}
 and satisfies the invariant equation:
 $$C_{4} = \varphi_0(C_{4}) \cup \varphi_1(C_{4}).$$
 
\noindent  For any Borel subset $E\subseteq\mathbb{R}$,  \(\mu_{4,\{0,2\}}\) satisfies the expression:
\begin{equation}\label{E202}
\mu_{4,\{0,2\}}(E)=\frac{1}{2}\mu_{4,\{0,2\}}(\varphi^{-1}_0(E))+\frac{1}{2}\mu_{4,\{0,2\}}(\varphi^{-1}_1(E)).
\end{equation}

\noindent Furthermore, Jorgensen and Pedersen \cite{jorgensen1998dense} constructed one spectrum of \(\mu_{4,\{0,2\}}\), i.e., 
 \begin{equation}\label{e2}
 	\Lambda_0:=\left\{\sum_{k=0}^{n}a_k 4^k: a_k\in\{0,1\},~n\in\mathbb{N}\right\}.
 \end{equation}
 They also proved that, for the space ${L^2(\mu_{3,\{0,2\}})}$,  there are at most two mutually orthogonal exponential functions, here $\mu_{3,\{0,2\}}$ is the $1/3$-Cantor measure, which generated by the IFS: $$\psi_1=\frac{x}{3}~~\text{and}~~ \psi_2=\frac{x+2}{3},$$ and it supported on the classical ternary Cantor set $C_{3}$, where
 $$C_{3}=\left\{ \sum_{k=1}^{n} 3^{-k} b_k : b_k \in \{0,2\},\, n \in \mathbb{N} \right\}.$$
 
\noindent  Similar to the equation (\ref{E202}), for any Borel subset $E\subseteq\mathbb{R}$, $\mu_{3,\{0,2\}}$ satisfies
 \begin{equation*}
 \mu_{3,\{0,2\}}(E)=\frac{1}{2}\mu_{3,\{0,2\}}(\psi^{-1}_0(E))+\frac{1}{2}\mu_{3,\{0,2\}}(\psi^{-1}_1(E)).
 \end{equation*}
 
 Since the publication of the above-mentioned important work \cite{jorgensen1998dense} by Jorgensen and Pedersen, it has sparked a large amount of research on the spectrallity  and related issues of fractal measures, and new research techniques have been developed, such as the compatible pair theory in one dimension, generalized to higher‑dimensional self‑affine measures via Hadamard triples, and investigated frame spectrality, Bernoulli convolutions and Moran measures (see, e.g., \cite{laba2002spectral,dutkay2019hadamard,an2014class,dai2012bernoulli,li2017spectrality}). Up to now, significant progress has been made in the pectral criteria, spectrum characterization and related classification problems, one can refer to \cite{dutkay2007analysis,dutkay2019hadamard,li2017spectrality,dai2016spectra,an2023product,chi2024moran,kong2025rational}. 
 
 The complex exponential orthogonal basis is good at characterizing smooth oscillatory signals with well‑established harmonic analysis theories. Nevertheless, its globally oscillatory basis functions lack dyadic localization, leading to poor convergence for piecewise constant, abruptly changing signals and  certain function spaces under fractal self‑similar measures (see, e.g., \cite{pinsky2002intro,daubechies1992ten,strichartz1994selfsimilar}). By contrast, the Walsh orthogonal basis is a dyadic piecewise constant orthogonal basis taking only \(\pm1\), with intrinsic dyadic localization. It yields faster convergence for piecewise constant signals, adapts to dyadic partitions and fractal measures, requires only addition and subtraction in computation, and preserves orthogonality under many fractal measures (refer to Example \ref{Example 1} and Example \ref{Example 2}). It serves as a crucial tool for studying dyadic harmonic analysis and square‑integrable functions on fractal spaces. 
 
 In conclusion, the exponential orthogonal basis cannot cover all analytical scenarios, making the study of the Walsh orthogonal basis theoretically indispensable   
 (see, e.g., \cite{Schipp1990,Walsh1923,farkov2012periodic,lang1998fractal,Rademacher1922,Fine1949,kaczmarz1935orthogonal}).

 To describe  the Walsh function system, we must first mention the Rademacher function system $\{r_n(x)\}_{n=0}^{\infty}$ as follows: 
 
 \bigskip
 
 \begin{definition}\label{D1} Let
 	$$r_{0}(x)=\left\{\begin{aligned}
 		1, &~\text { for } x \in[0,1 / 2); \\
 		-1, &~\text { for } x \in[1 / 2,1),
 	\end{aligned}\right.$$
 	and $r_{n}(x) := r_{0}(2^{n} x),$ $n\in\mathbb{N}^+$. Then these functions $r_n(x)$ are called the Rademacher functions and the family $\{r_n(x)\}_{n=0}^{\infty}$ are called the Rademacher function system.
 \end{definition}
 
 \bigskip
 
 The Radmacher function system was systematically proposed by H. Radmacher \cite{Rademacher1922} in 1922. Shortly after its appearance, Rademacher function began to be widely used in various fields of mathematics, such as Banach space theory, operator theory, harmonic analysis \cite{albiac2006topics,astashkin2020rademacher}, and it gradually became the classic research object of fractal geometry \cite{feng2005limited}, probability theory and orthogonal series theory \cite{zygmund2002trigonometric}. However, Rademacher function system is an incomplete orthogonal system defined on the unit interval $[0,1)$ \cite[Corollary 1.3]{astashkin2020rademacher}. 
 One year later, the famous mathematician J. L. Walsh \cite{Walsh1923} also constructed a piecewise constant complete standard orthogonal system with only the value of \(\pm1 \), which later became the Walsh function system $\{w_n(x)\}_{n=0}^{\infty}$.  In 1932, Paley \cite{Paley1932} proved that every Walsh function can be expressed as the product of a finite number of Radmach functions, which means that the system of Walsh functions can be regarded as a completion of the system of Radmach functions, revealing a profound connection between these two systems of functions.

 Walsh function systems play a significant role in both pure mathematics and applied mathematics since its birth. On the theoretical side, it provides core mathematical tools for dyadic harmonic analysis~\cite{Fine1949,Schipp1990,Golubov1991}, Hardy space
 theory~\cite{Weisz1994} and  orthogonal function analysis~\cite{Alexits1961}. On
 the practical application side, the Walsh system has been
 widely applied to signal denoising, image compression, pattern
 recognition, synthesis of multitone signals, quantum
 computation~\cite{Harmuth1972,Beauchamp1975,Ahmed1975,Nielsen2000,Mallat2009}. Compared with classical exponential orthogonal systems, the Walsh system is better matched to the discrete,
 high-speed, and low-complexity architecture of modern digital
 information systems, and it remains a central research object in applied
 mathematics,  with significant
 theoretical value and broad application prospects. It is precisely this
 dual importance that motivates the present work.

 From the above, we know that the Walsh function system is formed by completing the Rademacher function system. More specifically, the Walsh system  $\left\{w_{n}(x)\right\}_{n=0}^{\infty}$  is obtained by taking all possible products of Rademacher functions defined in Definition \ref{D1}. We shall use the following Paley's method to enumerate the Walsh system. 
 
 \bigskip
 
 \begin{definition}\cite{Schipp1990,Walsh1923}\label{DD2}
  Let $n$ be a natural number with the dyadic expansion $$n=\sum_{i=0}^{k} n_{i} 2^{i},$$ where $n_{i}=0$  or  $1$  for  $i=0,1, \ldots, k-1$  and $n_{k}=1$. Setting
 \begin{equation}\label{EE3}
 	w_{n}(x):=\prod_{i=0}^{k}r_{i}(x)^{n_{i}}.
 \end{equation} 
 Then we call $w_{n}(x)$ a Walsh function and $\{w_{n}\}_{n=0}^{\infty}$ a Walsh function system.
 \end{definition}
 
 \bigskip
 
 \noindent The following are the graphs of the first six Walsh functions.
 
 \begin{figure}[H]
 	\begin{minipage}[t]{0.4\linewidth}
 		\centering
 		\includegraphics[width=6cm,height=3cm]{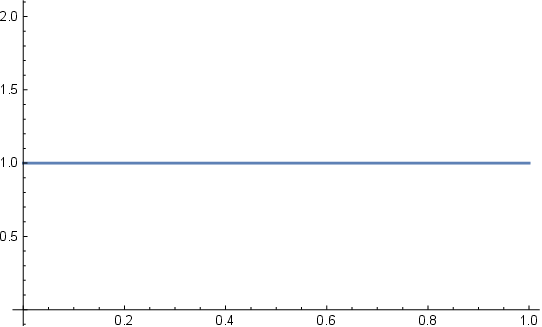}\\
 		\caption{$w_0(x)$}
 	\end{minipage}%
 	\hfill
 	\begin{minipage}[t]{0.4\linewidth}
 		\centering
 		\includegraphics[width=6cm,height=3cm]{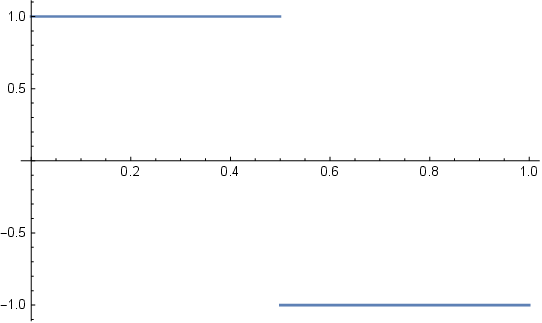}\\
 		\caption{$w_1(x)=r_0(x)$}
 	\end{minipage}%
 \end{figure}
 \hfill
 \begin{figure}[H]
 	\begin{minipage}[t]{0.4\linewidth}
 		\centering
 		\includegraphics[width=6cm,height=3cm]{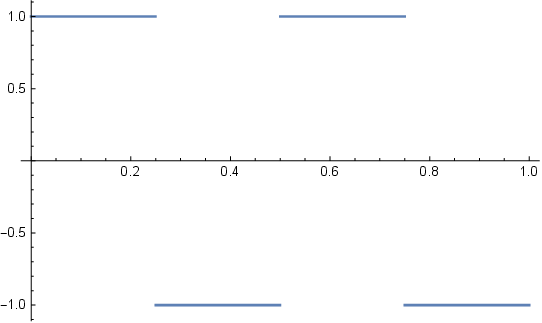}\\
 		\caption{$w_2(x)=r_2(x)$}
 	\end{minipage}%
 	 	\hfill
 	\begin{minipage}[t]{0.4\linewidth}
 		\centering
 		\includegraphics[width=6cm,height=3cm]{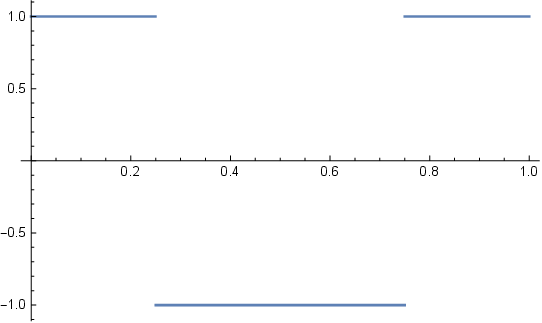}\\
 		\caption{$w_3(x)=r_1(x)r_2(x)$}
 	\end{minipage}%
 \end{figure}
 \hfill
 \begin{figure}[H]
 	
 	\begin{minipage}[t]{0.4\linewidth}
 		\centering
 		\includegraphics[width=6cm,height=3cm]{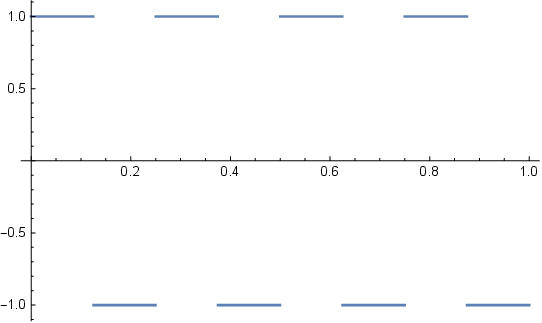}\\
 		\caption{$w_4(x)=r_3(x)$}
 	\end{minipage}%
 	\hfill
 	\begin{minipage}[t]{0.4\linewidth}
 		\centering
 		\includegraphics[width=6cm,height=3cm]{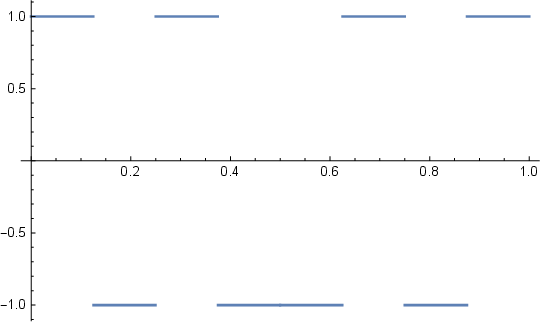}\\
 		\caption{$w_5(x)=r_2(x)r_3(x)$}
 	\end{minipage}%
 \end{figure}
 
 \bigskip
 
Similar to the concepts of spectral measure and spectrum, we naturally have the following definition:

 \bigskip

 \begin{definition}
	Let $\mu$ be a probability Borel measure with  compact support on $\mathbb{R}^d$. We call $\mu$ a \textit{\textbf{Walsh spectral measure}} if there exists a countable set $\Lambda\subseteq\mathbb{N}^d$ such that the family of $d$-dimensional Walsh functions
	\[
	\big\{w_{\boldsymbol{\lambda}}(x)=\prod_{j=1}^d w_{\lambda_j}(x_j)\;\big|\; \boldsymbol{\lambda}=(\lambda_1,\dots,\lambda_d)\in\Lambda,~{x} = (x_1, x_2, \dots, x_d) \in \mathbb{R}^d\big\}
	\]
	forms an orthonormal basis for  $L^2(\mu)$. Such a set $\Lambda$ is called a \textit{\textbf{Walsh spectrum}} of $\mu$.
\end{definition}

 \bigskip
 
It should be pointed out that, in this paper, we  only consider the one-dimensional case, that is, $d = 1$.
 
\subsection{Main results}

In this subsection, we present the main results of this paper in three parts. The first part investigates the existence of Walsh function systems in two well-known fractal measure spaces $L^2(\mu_{4,\{0,2\}})$ and $L^2(\mu_{3,\{0,2\}})$. In the second part, we examine the conditions under which the spectrum $\Lambda_{0}$ in equation (\ref{e2}) remains a spectrum of  measure $\mu_{4,\{0,2\}}$ after a transformation. In the third part, we study the possibility of taking Rademacher function system as orthogonal basis in fractal measure space $L^2(\mu)$.

\medskip

In the following, unless otherwise specified, $\Lambda_0$ is consistent with the expression (\ref{e2}).
\subsubsection{Walsh function systems in  $L^2(\mu_{4,\{0,2\}})$ and $L^2(\mu_{3,\{0,2\}})$}

Theorem 1 below shows that, for the ${1}/{4}$-Cantor measure $\mu_{4,\{0,2\}}$, the Hilbert space $L^2(\mu_{4,\{0,2\}})$  does indeed have a Walsh orthogonal basis. And coincidentally, the spectrum $\Lambda_0$ in equation (\ref{e2}) of the exponential orthogonal basis is also the spectrum of the Walsh orthogonal basis.

\bigskip

\begin{theorem}\label{T1}
	The Hilbert space $L^2(\mu_{4,\{0,2\}})$ has an Walsh orthonormal basis $$\left\{w_{\lambda}(x):\lambda\in \Lambda_0\right\}.$$
\end{theorem}

In the third section, after the proof of Theorem \ref{T1} is completed, we will give two examples, which show that for some functions, walsh orthogonal basis can better approximate the function than exponential orthogonal basis.

A classical result in \cite{jorgensen1998dense} by Jorgensen and Pedersen asserts that the 1/3-Cantor measure \(\mu_{3,\{0,2\}}\) admits at most two pairwise orthogonal exponentials in $L^2(\mu_{3,\{0,2\}})$, and hence \(\mu_{3,\{0,2\}}\) is not a spectral measure. The following theorem shows the difference between walsh function and exponential function in $L^2(\mu_{3,\{0,2\}})$.

\bigskip

\begin{theorem}\label{T2}
There are at least four mutually orthogonal walsh functions in the Hilbert space $L^2(\mu_{3,\{0,2\}})$.
\end{theorem}

\bigskip

\subsubsection{Translation and scaling  transformation of Walsh spectrum $\Lambda_0$  of $\mu_{4,\{0,2\}}$}

\bigskip

In the theory of spectral measures, aside from determining spectrality of a singular fractal measure measure $\mu$, another  fundamental question is: 
\textbf{For a given spectral pair $(\mu,\Lambda)$, under what conditions will spectrum $\Lambda$ remain a spectrum of $\mu$  after undergoing  translation or scaling transformation?}  Especially, for the problem of scaling spectrum (also called the problem of spectral eigenvalue or complete number), Strichartz \cite{Strichartz2000} first discovered that the spectrum $\Lambda_{0}$ of $\mu_{4,\{0,2\}}$ is still a spectrum  after multiplying by 5, and the convergence of different spectrum is also very different. On this basis, many scholars have conducted in-depth research on this kind of problems. The reader may refer to \cite{an2022spectra,DutkayHaussermann2016,DutkayKraus2018,fu2017scaling,he2019spectral,laba2002spectral,li2022spectral,lu2026spectral,Strichartz2000} for more details. As is well known, it is very difficult to fully characterize the scaling problem of exponential spectrum. However, for the Walsh spectrum, Theorems \ref{T4} and \ref{T5} below provide a complete answer to this problem.

\bigskip

\begin{theorem}\label{T3}
	For any $t\in\mathbb{N}$, the family of functions
	$$\left\{w_{t\oplus \lambda}(x):\lambda\in \Lambda_0\right\}$$
	forms an orthonormal basis in $L^2(\mu_{4,\{0,2\}})$.
\end{theorem}

\bigskip

\begin{theorem}\label{T4}
	If and only if $t\in\{1, 1+2\cdot4^i: i\in\mathbb{N}\}$, the family of functions 
	$$\left\{w_{t\lambda}(x):\lambda\in \Lambda_0\right\}$$
	forms an orthonormal basis in $L^2(\mu_{4,\{0,2\}})$.
\end{theorem}

\bigskip

\begin{theorem}\label{T5}
$t=1$ is the unique positive integer such that for every integer $n\geq 1$, the family of functions
	$$\left\{w_{t^n\lambda}(x):\lambda\in \Lambda_0\right\}$$
	forms an orthonormal basis in $L^2(\mu_{4,\{0,2\}})$.
\end{theorem}

\subsubsection{Rademacher function system in $L^2(\mu)$ }

For fractal spectral measures, a large number of known conclusions indicate that its spectrum may be a countable true subset of a set of natural numbers. An interesting question is: 
\textbf{Conversely, for a given countable true subset $\Lambda$ of natural numbers $\mathbb{N}$, is there a fractal measure $\mu$ such that $\Lambda$ is one of its spectrum?}  
This question can be regarded as an inverse problem in spectral measure theory. The following   Theorem \ref{T6} below indicates that this may not necessarily hold true.

\bigskip

\begin{theorem}\label{T6}
	For any non-atomic Borel probability measure $\mu$, the Rademacher function system $\{r_n(x)\}_{n=0}^{\infty}$ cannot form an orthogonal basis in $L^2(\mu)$.
\end{theorem}

\bigskip

\begin{remark}
Clearly, non-degenerate self-similar and Moran measures (i.e., the IFS has at least two distinct mappings with positive weights) satisfying the open set condition are non-atomic Borel probability measures, and therefore satisfy the hypothesis of Theorem~\ref{T6}.
\end{remark}

\section{Preliminaries}

In this section, we will introduce some notations and terminology that will be used later, and present some known results regarding the Rademacher and Walsh functions.

\medskip

Let $x$ be any real number, which can be decomposed as  $$x = \lfloor x \rfloor + (x),$$ where $\lfloor x \rfloor \in \mathbb Z$ denotes the integer part and $(x) \in [0,1)$ the fractional part. The binary expansions of $\lfloor x \rfloor$ and $(x)$ are $$\lfloor x \rfloor:= \lfloor x_0,x_1,\cdots \rfloor_2=\sum_{i=0}^{\infty}{x_{i}}{2^{i}}$$ and $$(x):=(x'_1,x'_2,\cdots)_2=\sum_{j=1}^{\infty}x'_j2^{-j},$$ respectively, where all $x_i, x'_{j}\in\{0,1\}$, $i\in \mathbb{N}$, $j\in \mathbb{N}^+$. Sometimes, in order to reflect the binary coefficients, we directly write $x$ as
\begin{equation}\label{E66}
x=\lfloor x_0,x_1,\cdots \rfloor_2+(x'_1,x'_2,\cdots)_2.
\end{equation}

\medskip

The following proposition \ref{P1} indicates that the value of the Rademacher function at a point $x$ is related to the binary interval to which that point belongs and the binary coefficients.

\medskip

\begin{proposition}\label{P1}\cite{astashkin2020rademacher,Golubov1991}
	Let $\Delta_n^k:= \left[\frac{k-1}{2^{n+1}},\frac{k}{2^{n+1}}\right), n\in\mathbb{N}$ and $ k=1,2,\dots,2^{n+1},$ be the $n$-th dyadic subintervals of  $[0,1)$. Then the Rademacher function
\smallskip
	$$r_n(x)= (-1)^{k-1}~~\text{or}~~r_n(x)= (-1)^{x_{n+1}},$$ 
\smallskip
	where $x=(x_{1},x_{2},\cdots,x_{n+1},\cdots)_2 \in \Delta_n^k.$
\end{proposition}

\begin{remark}
	In fact, there is a geometric intuition in Proposition \ref{P1}: From the Definition \ref{D1}, it can be seen that the Rademacher function $r_n(x)$ takes alternating values of 1 and -1 from left to right over the $n$-order binary interval. This makes the first equation in (\ref{E66}) obvious. On the other hand, if $x$ belongs to $\Delta_n^k$, this means that $$x_{n+1}=k \pmod{2},$$ and thus the second equation in (\ref{E66}) holds.
	
\end{remark}

\bigskip

The following propositions \ref{PP2} and \ref{P44} show the profound relationship between Walsh function and Rademacher function, and also reflect the important properties of Walsh function itself. To ensure the completeness of this article, we provide the proof of these propositions.

\bigskip

\begin{proposition}\cite{Golubov1991}\label{PP2}
	Let $n\in\mathbb{N}^+$  with binary expansion $n=\sum_{i=0}^{k} n_{i} 2^{i}$, $n_i\in\{0,1\}$ for $i=0,1,\cdots,k-1$ and $n_k=1$. Then $$w_{n}(x)=r_{k}(x) w_{n-2^{k}}(x).$$ In particular, taking $n=2^k$, we have $w_{2^{k}}(x)=r_{k}(x)$.
\end{proposition}

\bigskip

\noindent\textbf{Proof.}
	 Note that the equation $n-2^{k}=\sum_{i=0}^{k-1} n_{i} 2^{i}$ holds, by the expression (\ref{EE3}) in the Definition \ref{DD2}, we have that $$w_{n}(x)=\prod_{i=0}^{k}r_{i}(x)^{n_{i}}= w_{n-2^{k}}(x)r_{k}(x).$$
	 
\noindent The conclusion of this proposition is obviously proved. \qed

\bigskip

 \begin{remark}
  The above proposition \ref{PP2} once again indicates that the Rademacher function system is a true subset of the Walsh function system.
  \end{remark}

\bigskip

In order to present several more profound properties of Walsh function, we first define a binary operation $\oplus$, call modulo-2 sum.

\bigskip

\begin{definition}
	Let $x,y\in \{0,1\}$ be two integers, we define {modulo-2 sum} as 
	$$x\oplus y=x+y\pmod 2.$$
\end{definition}

\bigskip

 More generally, we have

\bigskip

\begin{definition}
	Let $x,y\in\mathbb{R}^+$ and suppose their binary expressions are $$x=\lfloor x_0,x_1,\cdots \rfloor_2+(x'_1,x'_2,\cdots)_2$$ and $$y=\lfloor y_0,y_1,\cdots \rfloor_2+(y'_1,y'_2,\cdots)_2,$$
	where all  $x_i,y_i\in \{0,1\}$. Denote the {modulo-2 sum} of $x$ and $y$ by
	$$x\oplus y=\lfloor x_0\oplus y_0,x_1\oplus y_1,\cdots \rfloor_2+(x'_1\oplus y'_1,x'_2\oplus y'_2,\cdots)_2.$$
\end{definition}

\bigskip

The following proposition \ref{P333} reveals the connection between modulo 2 addition and ordinary addition operations.

\bigskip

\begin{proposition}\label{P333}
	Let $x, y\in \mathbb{N}$ with the binary expensions $$x=\sum_{k=0}^{\infty}x_k2^k~~ \text{and}~~  y=\sum_{k=0}^{\infty}y_k2^k, ~~~ \text{all}~x_k, y_k\in\{0,1\}.$$
	If $x_ky_k=0$ for each $k\in \mathbb{N}^+$, then $x+y=x\oplus y.$
\end{proposition}

\bigskip

\noindent\textbf{Proof.}
	Note that the expression $x_ky_k=0$ means that there is at least one of $x_k$ and $y_k$ is equal to $0$. This implies that $x_k\oplus y_k=x_k+y_k$. Therefore, it is easy to obtain that
	$$x+y=\sum_{k=0}^{\infty}(x_k+y_k)2^k=\sum_{k=0}^{\infty}(x_k\oplus y_k)2^k=x\oplus y.$$ The proof of the proposition is complete.\qed

\bigskip  

\begin{remark}
	Note that every binary rational point has two expansions, one of which is finite (ending in 0), and the other is infinite (ending in $1$).  We agree that all binary rational points discussed below will be presented in finite form.
\end{remark}

%\noindent\textbf{Walsh-Kaczmarz.}

%\begin{definition} Let $n$ be an integer with dyadic expansion $n=\sum_{i=0}^{k} n_{i} 2^{i},$   $n_{i}=0$ or $1$ for  $i=0,1, \ldots, k.$
% $$w_{n}^K(x)=\prod_{i=0}^{k}\left(r_{i+1}(x)\right)^{\varepsilon_{i}}=r_{k}(x) \prod_{i=0}^{k-1}\left(r_{i}(x)\right)^{\varepsilon_{i}},$$
%  where $\varepsilon_{i}=n_{i}\oplus n_{i+1}$ for $n=1,2,\cdots,k-1$, and $\varepsilon_{k}=n_k.$
%\end{definition}

%\bigskip

\bigskip

\begin{proposition}\cite{Golubov1991} \label{P44}
 For the Walsh function system $\{w_n(x)\}_{n=1}^{\infty}$, the following properties holds:
	
 (i) The finite product of integer powers of Rademacher functions is a Walsh function. 
	
	\medskip
	
 (ii) The product of two Walsh functions $w_m(x)$ and $w_n(x)$ coincides identically with a third Walsh function. More  specifically, we have $$w_m(x)\cdot w_n(x)=w_{m\oplus n}(x).$$ 
								
 (iii) Let $w_{n}(x)$ be any Walsh function and $x, y\in [0,1)$, then 
	$$w_{n}(x)\cdot w_{n}(y)=w_{n}(x \oplus y).$$
\end{proposition}

\noindent\textbf{Proof.} (i) Let $F(x)=\prod_{n\in E} r_n(x)^{m_n}$ be any finite product of integer powers of Rademacher functions, where $E\subseteq\mathbb{N}$ is a finite index set and $m_n\in\mathbb{Z}$. Since $r_k(x)^2=1,$ we have  $$r_n(x)^{m_n}=r_n(x)^{m_n(\bmod2)}.$$ Set $b_n=m_n~(\bmod 2)$, clearly, $b_n\in\{0,1\}$. Now, taking $l=\sum_{n\in S}b_n 2^{n}$, then
\[
F(x)=\prod_{n\in S} r_n(x)^{b_n}=w_l(x).
\]
Hence $F(x)$ is a Walsh function.

(ii) Suppose  $m_i, n_i\in\{0,1\}$ ($i\ge 0$) are the binary coefficients of $m$ and $n$, respectively.  Then $$(m\oplus n)_i=m_i+n_i~ (\bmod{2}).$$ It follows that

\[
\begin{aligned}
	w_m(x)w_n(x) &= \prod_{i\ge 0} r_i(x)^{m_i+n_i} \\
	&= \prod_{i\ge 0} r_i(x)^{m_i+n_i~(\bmod 2)} \\
	&= \prod_{i\ge 0} r_i(x)^{(m\oplus n)_i}\\&=w_{m\oplus n}(x).
\end{aligned}
\]

(iii) Since $x, y\in [0,1)$, we can assume that $x_i, y_i\in\{0,1\}$ ($i\ge 1$) are the binary coefficients of $x$ and $y$, respectively. Then

\[
\begin{aligned}
	w_n(x)w_n(y)&=\prod_{i\ge 0} r_i(x)^{n_i}\cdot\prod_{i\ge 0} r_i(y)^{n_i} \\
	&= (-1)^{\sum_{i\ge 0} n_{i}x_i}\cdot (-1)^{\sum_{i\ge 0} n_{i}y_i} \\
	&= (-1)^{\sum_{i\ge 0} n_{i}(x_i+y_i)} \\
	&= (-1)^{\sum_{i\ge 0} n_{i}\left(x_i+y_i~(\bmod 2)\right)}\\
	&= (-1)^{\sum_{i\ge 0} n_{i}(x_i\oplus y_i)} 
	\\
	&= w_n(x\oplus y).
\end{aligned}
\]
This completes the proof. \qed

\bigskip

The following two theorems, Stone--Weierstrass theorem (Theorem \ref{Stone}) and the Uniqueness theorem of holomorphic functions (Theorem \ref{Uniqueness Theorem}), are renowned theorems in real and complex analysis, respectively. They are frequently utilized in subsequent proofs, and here we provide their specific descriptions.

\bigskip

\begin{theorem}\cite{rudin1976principles}(Stone--Weierstrass Theorem)\label{Stone}
	Let $X$ be a compact Hausdorff space, and let $\mathcal{A}$ be a subalgebra of $C(X,\mathbb R)$. Suppose that

(i) $\mathcal{A}$ contains all constant functions;
	
(ii) $\mathcal{A}$ separates points of $X$, i.e., for any distinct $x,y\in X$, there exists some $f\in\mathcal{A}$ such that $f(x)\neq f(y).$ Then $\mathcal{A}$ is dense in $C(X,\mathbb R)$ with respect to the uniform norm.
\end{theorem}

\bigskip

\begin{theorem}\cite{ahlfors1979complex}(Uniqueness Theorem )\label{Uniqueness Theorem}
	Let $D\subset\mathbb{C}$ be a domain, and let $f,g$ be two holomorphic functions on $D$.
	If the set
$
	S=\{z\in D: f(z)=g(z)\}
$
	has an accumulation point in $D$, then $$f(z)\equiv g(z)$$ for all $z\in D$.
	In particular, if an entire function $f(z)$ equals a constant $A$ on a set $E\subseteq\mathbb{C}$ with an accumulation point in $\mathbb{C}$, then $f(z)\equiv A$ for all $z\in\mathbb{C}$.
\end{theorem}

\bigskip

\section{Proof  of main Theorems}

To prove Theorem \ref{T1}, we need to do some preparatory work.

\bigskip

\begin{lemma}\label{Lemma 2}
	For any $x\in [0,1)$ and $n\in\mathbb{N}^+$, we have
	$$w_n\biggl(\frac x4\biggr)=w_m(x)~~\text{and}~~w_n\biggl(\frac x4+\frac 12\biggr)=(-1)^{n_0}w_m(x),$$ where $m=\frac{n-n_0-2n_1}{4}$, $n_0$ and $n_1$ are the first two coefficients of the binary expansion of $n$.
\end{lemma}

\bigskip

\noindent\textbf{proof.}
Suppose that the binary expansion of $x\in [0,1)$ is 
	$$x=(x_1, x_2,\cdots)_2,~~ \text{each}~x_i\in\{0,1\}~ \text{but not all are 1}.$$ Then
	$$\frac{x}{4}=(0,0,x_1, x_2,\cdots)_2~~\text{and}~~ \frac{x}{4}+\frac{1}{2}=(1,0,x_1, x_2,\cdots)_2.$$ 
	According to the proposition \ref{P1}, we have that
	$$r_0\left(\frac{x}{4}\right)= r_1\left(\frac{x}{4}\right)=(-1)^0=1,$$ and $$ r_{i+2}\left(\frac{x}{4}\right)=(-1)^{x_{i+1}}=r_i(x)~~\text{for each}~i\ge 0.$$
	By putting them into the expression (\ref{EE3}) of the Walsh function, we get that
	\begin{align*}
		w_n\left(\frac{x}{4}\right) &= \prod_{i=0}^{k} r_i\left(\frac{x}{4}\right)^{n_i}\\
		&= 1^{n_0}\cdot 1^{n_1}\cdot \prod_{i=0}^{k-2} r_{i+2}\left(\frac{x}{4}\right)^{n_{i+2}} \\
		&= \prod_{i=0}^{k-2} r_i(x)^{n_{i+2}} \\
		&= w_m(x).
	\end{align*}
	The last equation is due to $m=\frac{n-n_0-2n_1}{4}=\sum_{i=0}^{k-2} n_{i+2} 2^{i}.$
	Similarly, for $\frac{x}{4}+\frac{1}{2}$, we obtain that 
	$$r_0\left(\frac{x}{4}+\frac{1}{2}\right)=-1,~~ r_1\left(\frac{x}{4}+\frac{1}{2}\right)=1,$$ and $$r_{i+2}\left(\frac{x}{4}\right)=(-1)^{x_{i+1}}=r_i(x)~~\text{for each}~i\ge 0.$$
	It follows that
	\begin{align*}
		w_n\left(\frac{x}{4}+\frac12\right)
		&= \prod_{i=0}^{k} r_i\left(\frac{x}{4}+\frac12\right)^{n_i} \\
		&= (-1)^{n_0}\cdot \prod_{i=0}^{k-2} r_i\left(\frac{x}{4}+\frac12\right)^{n_{i+2}} \\
		&= (-1)^{n_0}\cdot \prod_{i=0}^{k-2} r_i(x)^{n_{i+2}} \\
		&= (-1)^{n_0} w_m(x).
	\end{align*}
	This completes the proof of the lemma. \qed
	
	\bigskip
 
\begin{lemma}\label{Lemma 3}
	Any two different Walsh functions $w_m(x)$ and $w_n(x)$ are orthogonal with respect to the measure $\mu_{4,\{0,2\}}$ if and only if any of the following statements holds:
	
	(i) The binary expansion of $m \oplus n$ has at least one coefficient equal to $1$ at even position.

	(ii) $m \oplus n\in  \mathbb{N} \setminus 2\Lambda_0$.
\end{lemma}

\bigskip

\noindent\textbf{proof.} Suppose that $$m=\sum_{i=0}^{\infty}m_i2^i~~\text{and}~~n=\sum_{i=0}^{\infty}n_i2^i, $$ where all $m_i, n_i\in \{0,1\}$. Denote $l:=\frac{m\oplus n-(m_0\oplus n_0)-2(m_1\oplus n_1)}{4}$. According to Lemma \ref{Lemma 2} and Proposition \ref{P44}, we have that
\begin{align*}
	\langle & w_m(x), w_n(x)\rangle_{L^2(\mu_{4,\{0,2\}})}\\
	&= \int_{[0,1)} w_m(x)\overline{w_n(x)}\,d\mu_{4,\{0,2\}} \\
	&= \int_{[0,1)} w_{m\oplus n}(x)\,d\mu_{4,\{0,2\}} \\
	&= \frac12 \int_{[0,1)} w_{m\oplus n}\left(\frac{x}{4}\right)d\mu_{4,\{0,2\}}
	+ \frac12 \int_{[0,1)} w_{m\oplus n}\left(\frac{x+2}{4}\right)d\mu_{4,\{0,2\}} \\
	&= \frac12 \int_{[0,1)} w_l(x)\,d\mu_{4,\{0,2\}}
	+ \frac12 \int_{[0,1)} (-1)^{m_0\oplus n_0} w_l(x)\,d\mu_{4,\{0,2\}} \\
	&= \frac{1+(-1)^{m_0\oplus n_0}}{2}\int_{[0,1)} w_l(x)\,d\mu_{4,\{0,2\}}.
\end{align*}
Now, let's further consider two cases:

\textbf{\emph{{Case 1:}}} If $m_0\oplus n_0=1$, then $\langle  w_m(x), w_n(x)\rangle _{L^2({\mu_{4,\{0,2\}}})}=0$.

\textbf{\emph{{Case 2:}}} If $m_0\oplus n_0=0$, then  $$\langle  w_m(x), w_n(x)\rangle _{L^2({\mu_{4,\{0,2\}}})}=\int_{0}^{1} w_{l}\left(x\right) d\mu_{4,\{0,2\}}.$$
Note that the binary expansion of $l$ starts with $m_2\oplus n_2$ as the first term, i.e.,
$$l=\lfloor m_2\oplus n_2, m_3\oplus n_3, m_4\oplus n_4, \cdots \rfloor_2$$
Similar to the previous discussion, we get that

\textbf{\emph{{Subcase 1:}}} If $m_2\oplus n_2=1$, then $\langle  w_m(x), w_n(x)\rangle _{L^2({\mu_{4,\{0,2\}}})}=0$.

\textbf{\emph{{Subcase 2:}}} If $m_2\oplus n_2=0$, then $$\langle  w_m(x), w_n(x)\rangle _{L^2({\mu_{4,\{0,2\}}})}=\int_{0}^{1} w_{l'}\left(x\right) d\mu_{4,\{0,2\}},$$ where
$l'=\frac{l-(m_2\oplus n_2)-2(m_3\oplus n_3)}{4}$.

Repeating the above steps, we conclude that $ w_m(x)$ and $w_n(x)$ are orthogonal if and only if there exists an even number $k$ such that $m_{k}\oplus n_{k}=0$.

(2)  Here we only need to prove that the set described in (i) is exactly the set  $\mathbb{N} \setminus 2\Lambda_0$.
 In fact, note that 
 $$
\begin{aligned}
2\Lambda_0&=\left\{2\sum_{k=0}^{n}a_{k} 4^{k}  \,:\, a_{k} \in \{0,1\},\, n \in \mathbb{N}\right\}\\&=\left\{\sum_{k=0}^{n}a_{k}  2^{2k+1} \,:\, a_{k} \in \{0,1\},\, n \in \mathbb{N}\right\}.
\end{aligned}$$
Obviously, $2\Lambda_0$ is the set of non-negative integers where the coefficients of  binary expansion at all even positions are equal to $0$. This means that set $2\Lambda_0$ is the complement of the set in (i) with respect to $\mathbb{N}$, so the conclusion of this lemma holds. \qed

\bigskip

\noindent\textbf{Proof of Theorem \ref{T1}.}~~
We divide the proof into two parts.

(1) {Orthogonality.} Let $m$ and $n$ be any two distinct elements in set $\Lambda_0$. Note that the following facts:

 (a) $m \oplus n\in \Lambda_0$.  That is, the elements in set $\Lambda_0$ are closed with respect to binary operation $\oplus$.
 Without loss of generality, suppose that $$m=\sum_{k=0}^{n_1}a_{k} 4^{k},~~n=\sum_{k=0}^{n_2}a'_{k} 4^{k} ~~\text{and}~~ n_1\ge n_2.$$
 Then $$m \oplus n=\sum_{k=0}^{n_2} (a_{k}\oplus a'_{k}) 4^{k}+\sum_{k=n_2+1}^{n_1}a'_{k} 4^{k} .$$ Since each $a_{k}\oplus a'_{k}$ and $a'_{k}$ belongs to $\{0,1\}$, the result is obvious.
 
 \smallskip
 
 (b) $\Lambda_0\cap2\Lambda_0=\{0\}$ and $\Lambda_0\cup2\Lambda_0=\mathbb{N}$. First, recall that 
 $$	\Lambda_0=\left\{\sum_{k=0}^{n}a_k 2^{2k}: a_k\in\{0,1\},~n\in\mathbb{N}\right\}.$$
 and
 $$	2\Lambda_0=\left\{\sum_{k=0}^{n}a_k 2^{2k+1}: a_k\in\{0,1\},~n\in\mathbb{N}\right\}.$$
Clearly, if all $a_k=0$, 0 belongs to both $\Lambda_0$ and $2\Lambda_0$. Now suppose there is a non-zero integer $x$ that satisfies $x\in \Lambda_0\cap2\Lambda_0$. Specifically, $x$ can be expressed as:
 $$x = \sum_{k=0}^{n} a_k\, 2^{2k} = \sum_{k=0}^{n'} a'_k\, 2^{2k+1},$$
 where all $a_k, a'_k\in \{0,1\}$. Observe that in the first expansion above, every binary coefficient of $x$ at  odd position is $0$, while in the second expansion, every binary coefficient at even position is $0$. By the  uniqueness of the binary expansion, this is impossible. Hence, we get that $\Lambda_0\cap2\Lambda_0=\{0\}$. Further, take any non-negative integer $\lambda$ and write its binary expansion
 \[
 \lambda=\sum_{k=0}^n \lambda_k 2^k,\quad \lambda_k\in\{0,1\},~~ k=0,1,\cdots,n.
 \]
 Separate the terms with even and odd indices, we have that
 \[
 \lambda=\underbrace{\sum_{k~\text{is even}} \lambda_{k}2^{k}}_{\in\Lambda_0}+\underbrace{\sum_{k~\text{is odd}} \lambda_{k}2^{k}}_{\in2\Lambda_0}.
 \]
 This implies that $\mathbb{N}\subseteq \Lambda_0+2\Lambda_0$, and the reverse inclusion relationship is obvious. Consequently, $\Lambda_0\cup2\Lambda_0=\mathbb{N}$.
 
 Therefore, based on the above facts (a) and (b), we assert that $m \oplus n\in  \mathbb{N} \setminus 2\Lambda_0$.  Combining this with Lemma \ref{Lemma 3}, we infer that $w_m$ and $w_n$  are mutually orthogonal.

 \smallskip
 
 (2) {Completeness.} Setting $\mathcal{A}=span\left\{w_{\lambda}(x):\lambda\in\Lambda_0\right\}$, then
 
 (a) Since $m,n\in \Lambda_0$ means that $m\oplus n\in \Lambda_0$, it forces that the product of any two functions in $\mathcal{A}$ still belongs to $\mathcal{A}$, which means that $\mathcal{A}$ is an algebra.
 
 (b) The constant function  $w_0(x)\equiv 1\in \mathcal{A}$.
 
 (c) For any two distinct points $x$ and $y$ in $C_4$, assume without loss of generality that 
 $$x=\sum_{j=1}^{\infty}\frac{x_j}{4^j}~~\text{and}~~
 y=\sum_{j=1}^{\infty}\frac{y_j}{4^j},\quad
 x_j,y_j\in\{0,2\}.$$
 Since $x\neq y$, there must be a minimum index $j_0$ that makes $x_{j_0}\neq y_{j_0}$. Now, taking $n=4^{j_0-1}\in\Lambda_0$, combining this with  $$x=\sum_{j=1}^{\infty}\frac{x_j}{4^j}=\sum_{j=1}^{\infty}\frac{\frac{x_j}{2}}{2^{2j-1}}, $$ we obtain that $$w_n(x)=w_{4^{j_0-1}}(x)=r_{2(j_0-1)}(x)=(-1)^{x_{2j_0-1}}=(-1)^{x_{j_0}/2}.$$
 Similarly, we have that
 $$w_n(y)=w_{4^{j_0-1}}(y)=r_{2(j_0-1)}(y)=(-1)^{y_{2j_0-1}}=(-1)^{y_{j_0}/2}.$$
 Therefore, it follows from $x_{j_0}\neq y_{j_0}$ that $w_n(x)\neq w_n(y)$. By the Stone-Weiestrass, we obtain that the family of walsh functions  $span\left\{w_{\lambda}(x):\lambda\in\Lambda_0\right\}$  is dense in $L^2{(\mu_{4,\{0,2\}})}$, and hence $\left\{w_{\lambda}(x):\lambda\in\Lambda_0\right\}$ forms an orthonormal basis in $L^2(\mu_{4,\{0,2\}})$. The proof of Theorem \ref{T1} is complete. \qed
 
 \bigskip
 
 \begin{example}\label{Example 1} 
 Let $C_4$ be the $1/4$-Cantor set defined in Equation (\ref{E222}) and let $$f(x)=I_{[0,1/4]\cap C_4}(x),~~ x\in C_4,$$ be the characteristic function on set $[0,1/4]\cap C_4$. Then 
 
 (i) $f(x)\in L^2{(\mu_{4,\{0,2\}})};$
 
 (ii) $f(x)$ can be accurately represented by the sum of finite Walsh functions,  but not by the sum of finite exponential functions.
 
 \bigskip
 
 \noindent\textbf{Proof.} 
 (i) Since $$\|f\|_{L^2(\mu_{4,\{0,2\}})}^2 = \int_{C_4} |f(x)|^2 d\mu_{4,\{0,2\}}(x) = \int_{[0,1/4]\cap C_4} 1\,d\mu_{4,\{0,2\}}(x)=\frac{1}{2},$$ the result is self-evident.
 
 (ii) In fact, using the Walsh orthogonal basis $\{w_{\lambda}(x), \lambda\in\Lambda_0\}$, we can easily get that $f(x)$ can be accurately expressed as $$f(x)=\frac{1}{2}w_0(x)+\frac{1}{2}w_1(x), ~~ x\in C_4.$$
 Therefore, for any point $x_0\in\mathbb{R}$, the error between functions $I_{[0,1/4]\cap C_4}(x_0)$ and $\frac{1}{2}w_0(x_0)+\frac{1}{2}w_1(x_0)$ is $0$.
 However, for the exponential orthogonal bases $$\{e^{2\pi i\lambda x}:\lambda\in\Lambda_0\},$$ we assert that $f(x)$ cannot be accurately represented by the sum of finite terms of the above exponential basis. In fact, assume that there exists a finite set $E\subset\Lambda_0$ such that $$f(x)=\sum_{\lambda\in E} a_\lambda e^{2\pi i\lambda x},~a_\lambda\in\mathbb{R},~x\in C_4.$$
 For simplicity, denote $g(x):=\sum_{\lambda\in E} a_\lambda e^{2\pi i\lambda x}$ and setting $$C_4^{(0)}=[0,\frac{1}{4}]\cap C_4, ~~~~C_4^{(2)}=[\frac{1}{2},\frac{3}{4}]\cap C_4.$$ Clearly, $C_4=C_4^{(0)}\cup C_4^{(2)}$. Note that $g(x)$ is an entire function on complex plane $\mathbb{C}$, and $0$ is an accumulation point of $C_4^{0}$. By the Uniqueness Theorem  of entire function (Theorem \ref{Uniqueness Theorem}) and  our assumption that $f(x)=g(x)$ for all $x\in C_4$, we obtain that $$g(x)\equiv g(0)=f(0)=1,~~x\in C_4.$$
 This is obviously in contradiction with $f(x)=0$ when $x\in C_4^{(2)}$.  \qed	
 \end{example}

 \bigskip
 
 \begin{example}\label{Example 2} 
 	Denote function $h:C_4\to\{1,2,3,4\}$ by
 	
 	\begin{equation*}\label{eq:four-valued}
 		h(x)=
 		\begin{cases}
 			1, & x\in[0,\frac1{16}]\cap C_4;\\[4pt]
 			2, & x\in[\frac18,\frac3{16}]\cap C_4;\\[4pt]
 			3, & x\in[\frac12,\frac9{16}]\cap C_4;\\[4pt]
 			4, & x\in[\frac58,\frac{11}{16}]\cap C_4.
 		\end{cases}
 	\end{equation*}
 	Then we can get the same conclusion as in Example \ref{Example 1}.
 	
 	\bigskip
 	
 	\noindent\textbf{Proof.} (i) For the sake of simplicity, let
 	\begin{equation*}
 	\begin{aligned}
 		E_1&=\left[0,\frac{1}{16}\right]\cap C_4,\quad\quad
 		E_2=\left[\frac{1}{8},\frac{3}{16}\right]\cap C_4,\\\\
 		E_3&=\left[\frac{1}{2},\frac{9}{16}\right]\cap C_4,\quad\quad
 		E_4=\left[\frac{5}{8},\frac{11}{16}\right]\cap C_4.
 	\end{aligned}
 	\end{equation*}
 	Then
 	\[
 	\begin{aligned}
 		&\|h\|_{L^2(\mu_{4,\{0,2\}})}^2 \\&= \int_{C_4} |h(x)|^2 d\mu_{4,\{0,2\}} \\& = \int_{E_1} 1^2 d\mu_{4,\{0,2\}} + \int_{E_2} 2^2 d\mu_{4,\{0,2\}} + \int_{E_3} 3^2 d\mu_{4,\{0,2\}} + \int_{E_4} 4^2 d\mu_{4,\{0,2\}} \\
 	 &=\frac{15}{2}.
 	\end{aligned}
 	\]
 	Thus, $h(x)\in L^2{(\mu_{4,\{0,2\}})}.$
 	
 	\medskip
 	
 \textup{(ii)} \textbf{Walsh expansion:} Note that the intervals $\left[0,\tfrac{1}{16}\right]$, $\left[\tfrac18,\tfrac{3}{16}\right]$, $\left[\tfrac12,\tfrac{9}{16}\right]$ and $\left[\tfrac58,\tfrac{11}{16}\right]$ are 4th-order binary intervals, by the Walsh orthogonal basis $\{w_{\lambda}(x), \lambda\in\Lambda_0\}$, we can assume that $$h(x)=aw_0(x)+bw_1(x)+cw_4(x),$$It follows that
 	\[
 	\begin{cases}
 		a+b+c=1;\\
 		a+b-c=2;\\
 		a-b+c=3;\\
 		a-b-c=4.
 	\end{cases}
 	\] where $a, b, c, d\in\mathbb{R}.$
 	By calculation, we get that $$a=\frac52,~~b=-1,~~ c=-\frac12.$$ Therefore,
 	\begin{equation*}
 		h(x)=\frac52\,w_0(x)-w_1(x)-\frac12\,w_4(x),\quad x\in C_4,
 	\end{equation*}
 	
 	\medskip
 	
 (iii) \textbf{Exponential expansion:} Taking a similar assumption as in Example \ref{Example 1}, we can derive a contradiction and infer that $h(x)$ also cannot be represented by the  finite term in the exponential orthogonal basis $\{e^{2\pi i\lambda x}:\lambda\in\Lambda_0\}$. \qed
 \end{example}

\bigskip

 \noindent\textbf{Proof of Theorem \ref{T2}.}~~We only need to prove that there are indeed four Walsh functions that are mutually orthogonal with respect to the $1/3$-Cantor measure $\mu_{3,\{0,2\}}$.
 On the one hand, it is noted that according to Table \ref{tab:group0167} below, the set $\{0,1,6,7\}$ forms an Abelian group under modulo-2 sum operation.

 On the other hand, through integral calculation (one can use mathematical software such as Matlab or Mathematica, etc.), we obtained that

 \[
\int_{[0,1]}  w_{\lambda}(x) d\mu_{3,\{0,2\}}= 0,
\]
where $\lambda\in \{0,1,6,7\}$.
The above facts mean that for any $\lambda_1, \lambda_2\in \{0,1,6,7\}$, the inner product
 
 \[
 \int_{[0,1]}  w_{\lambda_1}(x) \overline{w}_{\lambda_2}(x) d\mu_{3,\{0,2\}}=\int_{[0,1]}  w_{\lambda_1\oplus \lambda_2}(x) d\mu_{3,\{0,2\}}= 0.
 \]
 
 \noindent Therefore, we conclude that there are at least four Walsh functions that are mutually orthogonal with respect to the measure $\mu_{3,\{0,2\}}$. 
 \qed

 \begin{table}[htbp]
 	\centering
 	\setlength{\tabcolsep}{22pt}
 	\renewcommand{\arraystretch}{2.5}
 	\begin{tabular}{c|c|c|c|c}
 		\hline
 		$\oplus$ & 0 & 1 & 6 & 7 \\
 		\hline
 		0 & 0 & 1 & 6 & 7 \\
 		\hline
 		1 & 1 & 0 & 7 & 6 \\
 		\hline
 		6 & 6 & 7 & 0 & 1 \\
 		\hline
 		7 & 7 & 6 & 1 & 0 \\
 		\hline
 	\end{tabular}
 	\caption{The modulo-2 sum operation $\oplus$ on the set $\{0,1,6,7\}$.}
 	\label{tab:group0167}
 \end{table}

 \begin{remark}
 In fact, using mathematical software Mathematica, we have verified that among the first thousand Walsh functions, we cannot find a fifth different Walsh function that is orthogonal to $w_0(x)$, $w_1(x)$, $w_6(x)$ and $w_7(x)$ with respect to the  $1/3$-Cantor measure  $\mu_{3,\{0,2\}}$.
 \end{remark}
 
 \bigskip
 
In order to prove theorem 3 and theorem 4, we need the following lemma 3, which shows the value of Walsh function on quaternary Cantor set $C_4$.
 
  \bigskip
 
 \begin{lemma}\label{lem:walsh-on-C4}
 	Let $x$ be any point in $C_4$ and $m$ be a positive integer. Denoting by $m^{\mathrm{ev}}$ the integer composed of the binary  even bits of $m$, then
 	\begin{equation*}\label{eq:walsh-ev}
 		w_{m}(x)=w_{m^{\mathrm{ev}}}(x).
 	\end{equation*}
 \end{lemma}
 
\noindent\textbf{Proof.} 
First, suppose that the binary expansion of $x\in[0,1)$ and $m\in \mathbb{N}^+$ are $$x=(x_1,x_2,x_3,\cdots)_2 ~~\text{and}~~ m=\lfloor m_0,m_1,m_3,\cdots \rfloor_2,$$ where each $x_i,m_i\in\{0,1\}, n\in\mathbb{N}^+.$
Note that for any $x\in C_4$, it can be expressed as $$x=\sum_{i=1}^{\infty}\frac{\varepsilon_i}{4^{i}}=\sum_{i=1}^{\infty}\frac{\varepsilon_i}{2^{2i}},~~ \text{each}~\varepsilon_i\in\{0,1\}, n\in\mathbb{N}^+.$$
This means that the binary expansion of $x$ satisfies
$$
x_{2i-1}=0,\quad x_{2i}=\varepsilon_i\quad(i\ge1).
$$
It follows that
\[
\sum_{i=0}^{\infty}m_ix_{i+1}=\sum_{i=1}^{\infty}m_{2i-1}x_{2i}
=\sum_{i=1}^{\infty}m_{2i-1}\varepsilon_i.
\]
Hence,
\begin{equation}\label{eq:wm}
	w_m(x)=(-1)^{\sum_{i=0}^{\infty}m_ix_{i+1}}=(-1)^{\sum_{i=1}^{\infty}m_{2i-1}\varepsilon_i}.
\end{equation}
On the other hand, by the definition of $m^{\mathrm{ev}}$, i.e., $$m^{\mathrm{ev}}=\lfloor m^{\mathrm{ev}}_0,m^{\mathrm{ev}}_1,m^{\mathrm{ev}}_2,\cdots \rfloor_2=\lfloor 0,m_1,0,m_3,0,m_5,\cdots \rfloor_2,$$ it yields that
\begin{equation}\label{eq:wmev}
w_{m^{\mathrm{ev}}}(x)=(-1)^{\sum_{i=0}^{\infty}m^{\mathrm{ev}}_ix_{i+1}}=(-1)^{\sum_{i=1}^{\infty}m_{2i-1}\varepsilon_i}.
\end{equation}
Comparing \eqref{eq:wm} and \eqref{eq:wmev}, we conclude that  	$w_{m}(x)=w_{m^{\mathrm{ev}}}(x)$ for any $x\in C_4$. \qed
 
 \bigskip
 
 \noindent\textbf{Proof of Theorem \ref{T3}.}~~
 Fix $t\in\mathbb{N}$. For every $\lambda\in\Lambda_{0}$, the Walsh functions satisfy the multiplicative identity $w_{t\oplus\lambda}(x)=w_{t}(x)\cdot w_{\lambda}(x)$. Restricting $x$ to $C_{4}$ and by Lemma \ref{lem:walsh-on-C4}, we obtain that
$$
 w_{t\oplus\lambda}(x)
 = w_{t}(x)\cdot w_{\lambda}(x)
 = w_{t^{\mathrm{ev}}}(x)\cdot w_{\lambda}(x)
 = w_{t^{\mathrm{ev}}\oplus\lambda}(x).
$$
 Since $t^{\mathrm{ev}}$ is obtained by zeroing all odd positions in the binary expansion of $t$, the $1$'s lie only at even positions, hence $t^{\mathrm{ev}}\in\Lambda_{0}$. Moreover, notice that $\Lambda_{0}$ is closed under the operation of modulo-2 sum. Therefore, as $\lambda$ ranges over $\Lambda_{0}$, the index $t^{\mathrm{ev}}\oplus\lambda$ also ranges over all of $\Lambda_{0}$, that is,
 \[
 \{\,t^{\mathrm{ev}}\oplus\lambda:\lambda\in\Lambda_{0}\,\}=\Lambda_{0}.
 \]
 Consequently, we obtain that
 \[
 \bigl\{w_{t\oplus\lambda}(x):\lambda\in\Lambda_{0}\bigr\}
 = \bigl\{w_{t^{\mathrm{ev}}\oplus\lambda}(x):\lambda\in\Lambda_{0}\bigr\}
 = \bigl\{w_{\lambda}(x):\lambda\in\Lambda_{0}\bigr\}.
 \]
 The right-hand side is exactly the standard Walsh orthonormal basis for $L^{2}(\mu_{4,\{0,2\}})$. Hence the family $\{w_{t\oplus\lambda}(x):\lambda\in\Lambda_{0}\}$ coincides with this basis, and is therefore itself an orthonormal basis in $L^{2}(\mu_{4,\{0,2\}})$. \qed
 \bigskip

 \noindent\textbf{Proof of Theorem \ref{T4}.}~~We will prove the necessity and sufficiency respectively.
 
  \text{ Sufficiency.} Assume $t=1+2\cdot 4^k$ for some $k\in\mathbb{N}$. Let $\lambda=\sum_{i=0}^{m}a_i4^i\in\Lambda_0$ with $a_i\in\{0,1\}$, $m\in\mathbb{N}$. Then
\begin{equation}\label{E8}
	 t\lambda=(1+2\cdot 4^k)\lambda=\lambda+\sum_{i=0}^{m}a_i\cdot 2^{2(i+k)+1}.
\end{equation}
 Note that in Equation \eqref{E8}, all non-zero terms of $\lambda$ are located in even positions of the binary expansion, while all non-zero terms of the second sum are located in odd positions, and there is no overlap between them. This implies that $$(t\lambda)^{\mathrm{ev}}=\lambda^{\mathrm{ev}}=\lambda.$$ It follows from Lemma \ref{lem:walsh-on-C4} that
 \[
 w_{t\lambda}(x)=w_{(t\lambda)^{\mathrm{ev}}}(x)=w_{\lambda}(x),~~x\in C_4.
 \]
 Therefore, $\{w_{t\lambda}(x):n\in\Lambda_0\}$ coincides with the standard basis $\{w_{\lambda}(x):\lambda\in\Lambda_0\}$ on $C_4$, and hence it is also an orthonormal basis in $L^2(\mu_{4,\{0,2\}})$.
 
 \smallskip
 \text{\text{ Necessity.}} We divide the proof into the following three steps. First, we suppose that $\{w_{t\lambda}(x):\lambda\in\Lambda_0\}$ is an orthonormal basis for $L^2(\mu_{4,\{0,2\}})$.
 
 \smallskip
 
 \text{{(1) }}$t$ must be an odd number. 
 
 If $t$ is even, then the first binary coefficient of $t\lambda$ is $(t\lambda)_0=0$ for all $\lambda\in\Lambda_0$. So by Lemma \ref{lem:walsh-on-C4}, for any $x\in C_4$, we have that
 \begin{equation*}
 	\begin{split}
 		w_{t\lambda}(x) &= w_{(t\lambda)^{\text{ev}}}(x)\\
 		&= \prod_{k=0}^{\infty} r_k(x)^{\left\lfloor (t\lambda)^{\text{ev}} \right\rfloor_k} \\
 		&= \prod_{i=0}^{\infty} r_{2i}(x)^{\left\lfloor t\lambda \right\rfloor_{2i}} \cdot \prod_{i=0}^{\infty} r_{2i+1}(x)^{0} \\
 		&= \prod_{i=1}^{\infty} r_{2i}(x)^{\left\lfloor t\lambda \right\rfloor_{2i}}.
 	\end{split}
 \end{equation*}
  From this equation, we can infer that any function in $\{w_{t\lambda}(x):\lambda\in\Lambda_0\}$ lack the factor $r_1(x)$.  Now we choose two points, $0$ and $1/2$, both of which belong to $C_4$. Note that $$0=(0,0,\cdots)_2~~\text{and}~~\frac{1}{2}=(1,0,\cdots)_2.$$
  It leads to $$w_{t\lambda}(0)=w_{t\lambda}(\frac{1}{2})=\prod_{i=1}^{\infty} r_{2i}(x)^{0}=1.$$
  Therefore, the function family $\{w_{t\lambda}(x):\lambda\in\Lambda_0\}$ cannot separate $0$ and $1/2$, which contradicts  the Stone--Weierstrass  criterion for density in $C(C_4)$. Hence $t$ is odd, and we can write 
  \begin{equation}\label{E9}
  	t=1+2s,~~ s\in\mathbb{N}.
  \end{equation}

\smallskip

(2) The quaternary coefficients of $s$ in equation \eqref{E9} can only be $0$ or $1$. 

Suppose that the quaternary expansion of $s$ is $$s=\sum_{i=0}^{m}b_i4^i,~~m\in\mathbb{N},~ b_i\in\{0,1,2,3\}.$$ If there exists some $b_{i_0}\in\{2,3\}$, then $2s$ must contains the term $4^{i_0+1}$ (arising from $2\cdot(2\cdot 4^{i_0})$ or from $2\cdot(3\cdot 4^{i_0})=4^{i_0+1}+2\cdot 4^{i_0}$).  Take $\lambda\in\Lambda_0$ and consider the following two cases:

\emph{\textbf{Case 1.}} If $\lambda=\sum_{k=0}^{n}a_k4^k\neq 0$. Without loss of generality, assume there is $a_{k_0}=1$, $k_0\in \{0,1,\cdots,n\}$.
  Then
$$
\begin{aligned}
	(t\lambda)^{ev} &= (\lambda + 2s\lambda)^{ev} \\
	&= \left(\sum_{k=0}^{n} a_k 4^k + 2s\sum_{k=0}^{n} a_k4^k\right)^{ev}\\
	&=\left(a_{k_0}4^{k_0}+4^{i_0+1}\cdot a_{k_0}4^{k_0}+\text{others}\right)^{ev}\\
	&=\left(2^{2k_0}+2^{2(k_0+i_0+1)}+\text{others}\right)^{ev}.
\end{aligned}
$$
Therefore,  for any $ x\in C_4$, by Lemma \ref{lem:walsh-on-C4}, we have that
$$w_{t\lambda}(x)=w_{(t\lambda)^{ev}}(x)=w_{(\lambda+2s\lambda)^{ev}}(x)=r_{2{k_0}}(x)r_{2(k_0+i_0+1)}(x)\cdots.$$

 \emph{\textbf{Case 2.}} If $\lambda=0$, then $w_{t\lambda}(x)=1$ for any $ x\in C_4;$
 
 \smallskip
 
\noindent The above two cases mean that any walsh function $w_{t\lambda}(x)$ either has at least two product factors or is equal to 1. As a result, any isolated Rademacher funtion cannot be generated by $\{w_{t\lambda}(x):\lambda\in\Lambda_{0}\}$, and thus the family is not complete. Therefore, we assert that $$b_i\in\{0,1\}~~\text{for all}~~i={0,1,\cdots,m}.$$

(3) $s$ has exactly one non-zero quaternary digit.

 Assume, for a contradiction, that $s$ has at least two non-zero quaternary digit. Let  $n_2> n_1\ge 0$ be the two smallest positions, that is
 \[
 s=4^{n_1}+4^{n_2}+\cdots.
 \]
 Setting $l=1+4^{n_2-n_1}\in\Lambda_0$, then $w_l{(x)}=r_1(x) r_{n_2-n_1}(x)$. We claim that $$l\notin\{(t\lambda)^{\mathrm{ev}}:\lambda\in\Lambda_0\}.$$ 
 In fact,  suppose on the contrary that there exists a $\lambda' =\sum_{k=0}^{n}a'_k4^k\in\Lambda_0$ satisfies 
 
\begin{equation}\label{eq:10}
	(t\lambda')^{\mathrm{ev}}=l.\end{equation}
	 Since \begin{equation}
 	\begin{aligned}
 	t\lambda'&=\lambda'+2s\lambda'\\ &=\sum_{k=0}^{n}a_k'4^k+ 2\big(4^{n_1}+4^{n_2}+\cdots\big)\sum_{k=0}^{n}a_k'4^k \\
 		&=\sum_{k=0}^{n}a_k'2^{2k}+ \sum_{k=0}^{n}a_k'2^{2(n_1+k)+1}+\sum_{k=0}^{n}a_k'2^{2(n_2+k)+1}+\cdots,
 	\end{aligned}
 	\label{eq:11}
 \end{equation}
\noindent the $0$-th bit of the binary expansion of  $(t\lambda')^{\mathrm{ev}}$ equals $a'_0$. As $\lfloor l\rfloor_0=1$, we get that $a'_0=1$.
 We now consider the $(2n_2+2)$-st bit of the binnary expansion of  $(t\lambda')^{\mathrm{ev}}$. By the equations (\ref{eq:10}) and (\ref{eq:11}), we have that
 
 (i) For $\sum_{k=0}^{n}a_k'2^{2k}$, all odd binary bits are equal to $0$, and $n<n_2+1$. In fact, if $n\ge n_2+1$, then  $2n\ge 2n_2+2>2(n_2-n_1)$. Note that the numbers $2n$ and $2(n_2-n_1)$  are the highest non-zero binary even bits of $\lambda'$ and $l$. Obviously, this is impossible; Hence, $a_{n_2+1}'=0,$ and it will not cause a carry-over with other terms.
 
 \smallskip
 
  (ii) For $ \sum_{k=0}^{n}a_k'2^{2(n_1+k)+1}+\sum_{k=0}^{n}a_k'2^{2(n_2+k)+1}$, the odd binary position $2n_2+1$ receives contributions from:

 (a)  $k=n_2-n_1$: $a'_{n_2-n_1} 2^{2n_2+1};$ 
 
  (b)  $k=0$: $a'_0\cdot 2^{2n_2+1}=2^{2n_2+1}.$

  In (a), if $a'_{n_2-n_1}=1$, then  the two terms (a) and (b) add to $2\cdot 2^{2n_2+1}=2^{2n_2+2}$, producing a carry into the even position $2n_2+2$. Hence, $\lfloor(t\lambda')^{\mathrm{ev}}\rfloor_{2n_2+2}=1$, which contradicts $\lfloor l\rfloor_{2n_2+2}=0$.
 If $a'_{n_2-n_1}=0$, then (a) and (b) do not generate carry, so $\lfloor ( t\lambda')^{\mathrm{ev}}\rfloor_{n_2-n_1}=0$, which contradicts $l_{n_2-n_1}=1$.

 Both of the above  cases lead to a contradiction, establishing the claim. Therefore $w_l(x)$ is a non-zero element of $L^2(\mu_{4,\{0,2\}})$ and by Lemma \ref{Lemma 3}, it is orthogonal to every $w_{t\lambda}(x)$. This contradicts the completeness of $\{w_{t\lambda}(x):\lambda\in\Lambda\}$.
 
Therefore, $s$ has exactly one non-zero quaternary digit, i.e., $s=4^t$ for some $t\geq 0$. Substituting it into $t=1+2s$ yields
 \[
t=1+2\cdot 4^k,\qquad k\in\mathbb N.
 \] 
This completes the proof of the theorem. \qed
 
 \bigskip
 
 \noindent\textbf{Proof of Theorem \ref{T5}.}~~Recall that $t\cdot\Lambda_0$ is a Walsh spectrum of $\mu_{4,\{0,2\}}$ if and only if $t=1$ or 
 $t=1+2\cdot 4^s$ for some $s\geq 0$. 
 
 If $t=1$, then $t^n\Lambda_0$ 
 is trivially a spectrum. 
 
 If $t=1+2\cdot 4^s$ for some $s\geq 0$. We consider the following two cases:
 
 \emph{\text{\textbf{Case 1.}} If $s=0$,} then $t=3$. Observe that $t^3=27=1+2\cdot 13$. Since $13$ is not a power of $4$, 
 $27\Lambda_0$ is not a spectrum of $\mu_{4,\{0,2\}}$, a contradiction.
 
 \emph{\text{\textbf{Case 2.}} If $s\geq 1$,} then 
 \[
 t^2=(1+2\cdot 4^s)^2=1+4^{s+1}+4^{2s+1}=1+2^{2s+2}(1+4^s).
 \]
 Since $s\geq 1$, the factor $1+4^s$ must be an odd integer. This implies that $2^{2s+1}(1+4^s)$ 
 is not a power of $4$, so $t^2$ cannot be written as the form of $1+2\cdot 4^s$ for any $s\geq 0$. 
 Therefore, $t^2\Lambda_0$ is not a spectrum of $\mu_{4,\{0,2\}}$, a contradiction.
 
 Consequently, $t=1$ is the unique solution, and the proof is complete.\qed

 \bigskip
 
 \noindent\textbf{Proof of Theorem \ref{T6}.}~~We first prove that there  is indeed an atomic probability measure $\mu$ such that the Rademacher system forms an orthonormal basis for $L^2(\mu)$. In fact, take an atomic probability measure $\mu=\delta_{x_0}$, where $\delta_{x_0}$ is the Dirac measure on a point $x_0\in [0,1)$. Obviously,
 the space $L^2(\mu)$ is a one-dimensional Hilbert space.
 Note that for any Rademacher function $r_n(x)$, it only takes values $\pm1$, so
 \[
 \|r_n(x)\|_{L^2(\mu)}^2=\langle r_n(x),r_n(x)\rangle_{L^2(\mu)}^2= |r_n(x_0)|^2 = 1.
 \]
 Therefore, by the well-known Parseval equation, $\{r_n(x)\}$ is an orthonormal basis of $L^2(\mu)$.
  This shows that the non-atomic assumption in the theorem is necessary.
 
  Now, let $\mu$  be a non-atomic Borel probability measure. We just need to prove that $$span\{r_n(x)\}\neq L^2(\mu).$$   Note that $r_0(x) r_1(x)\in L^2(\mu)$, this is due to
 
\[
\int_{[0,1]} \left| r_0(x) r_1(x) \right|^2 d\mu = \int_{[0,1]} 1\, d\mu = 1 < +\infty.
\]
We now suppose that $r_0(x) r_1(x)$ can be linearly represented by Rademacher function system, that is,
\begin{equation}\label{E12}
	r_0(x) r_1(x)=\sum_{n=0}^{\infty}c_nr_n(x),
\end{equation}  where the coefficient $$c_n=\langle r_0(x) r_1(x), r_n(x) \rangle = \int_{[0,1]} r_0(x) r_1(x) r_n(x) \, d\mu.$$  By Parseval equation, we know that
\begin{equation}\label{E13}
\| r_0(x) r_1(x) \|^2 = \sum_{n=0}^{\infty} c_n^2 = 1.
\end{equation}
\noindent Note that all $r_n(x)=\pm 1$, hence by the equation (\ref{E12}), we have that
\begin{align*}
	\big(r_0(x)r_1(x)\big)^2
	&=\left(\sum_{n=0}^{\infty} c_n r_n(x)\right)^2 \\
	&=\sum_{n=0}^{\infty} c_n^2 + 2\sum_{0\le m<n<\infty} c_m c_n r_m(x) r_n(x) \\
	&= 1.
\end{align*}
Combining with the equation (\ref{E13}), we infer that
$$\sum_{0\le m<n<\infty} c_m c_n r_m(x) r_n(x)=\sum_{0\le m<n<\infty} c_m c_nw_{2^m\oplus 2^n}(x)=0.$$
Since any two elements in the Walsh function system $\{w_n(x)\}_{n=0}^{\infty}$ are mutually orthogonal with respect to the Lebesgue measure, it follows that $$c_n c_m=0~~\text{for all}~~ 0\le m<n<\infty.$$ 
This means that there is at most one non-zero term in the sequence $\{c_n\}_{n=0}^{\infty}$. We now consider the following cases: 

 \emph{\textbf{Case 1.}} If all $c_k=0$, by the expression (\ref{E12}), it is easy to see that $r_{0}(x)r_1(x)=0$, which is clearly impossible.

\emph{\textbf{Case 2.}} If there is a unique $c_{k_0}\neq 0$, by the equation (\ref{E13}), we have  $c_{k_0}^2=1$ and thus $c_{k_0}$ is equal to $1$ or $-1$. Furthermore,  we obtain that 
\begin{equation}\label{E14}
r_0(x) r_1(x)=r_{k_0}(x),
\end{equation}
or 
\begin{equation}\label{E15}
r_0(x) r_1(x)=-r_{k_0}(x).
\end{equation}
By  the above equations (\ref{E14}) and (\ref{E15}), we have that

\emph{\textbf{Subcase 1.}} If $k_0=0$, then $r_1(x)\equiv1$ or $r_1(x)\equiv-1,$ and this is obviously impossible.
 
\emph{\textbf{Subcase 2.}} If $k_0=1$, then $r_0(x)\equiv1$ or $r_0(x)\equiv-1,$ and this is also obviously impossible.

\emph{\textbf{Subcase 3.}} If $k_0\ge 2$, multiply both sides of equation (\ref{E14})  by $r_{k_0}(x)$, we obtain that
$$r_0(x) r_1(x) r_{k_0}(x)=1.$$ It follows that
$$w_{2^{0+1+k_0}}(x)=1.$$
Clearly, this is a contradiction.
For the equation (\ref{E15}), following the same steps, we can obtain that  $$w_{2^{0+1+k_0}}(x)=-1,$$  which is clearly incorrect as well. This completes the proof of the theorem \ref{T6}.\qed

\bigskip\bigskip

\noindent\textbf{Acknowledgments} The author thanks the anonymous referees for their careful reading and constructive suggestions.

\bigskip

\noindent\textbf{Funding} {This work was supported by the Science and Technology Project of Guizhou Province (Qiankehe Foundation QN [2026] 005-16) and the National Natural Science Foundation of China (Grant No. 12371087).}

\end{document}